\documentclass[12pt]{article}
\usepackage[a4paper,margin=27mm,headheight=14pt]{geometry}
\usepackage{amsmath,amssymb,amsthm,booktabs,array}
\usepackage[T1]{fontenc}
\usepackage{lmodern}
\usepackage[expansion=false]{microtype}
\usepackage{graphicx,ifpdf}
\usepackage[hidelinks]{hyperref}
\ifpdf
  \DeclareGraphicsExtensions{.pdf,.eps}
\else
  \DeclareGraphicsExtensions{.eps}
\fi
\newtheorem{theorem}{Theorem}

\newcommand{\seq}[1]{\langle #1\rangle}
\newcommand{\pf}{\par\noindent{\bf Proof.}\enspace}
\newcommand{\qedm}{\hfill$\Box$\par}

\begin{document}
\title{The ST conjecture on longest paths and its revised version}
\author{\hskip -10mm Rong Du and Xingzhi Zhan\thanks{Corresponding author}\\[6pt]
\small Department of Mathematics, East China Normal University, Shanghai 200241, China}
\date{13 December 2026}
\maketitle
\footnotetext{E-mail addresses: rdu@math.ecnu.edu.cn (R. Du),  zhan@math.ecnu.edu.cn (X. Zhan)}

\begin{abstract}
In 2024, the second author posed the following conjecture:  Suppose that the vertex set of a graph $G$ consists of two disjoint sets $S$ and $T$ such that (1) $G[S]$ is an $(x,y)$-path $P$ and $T$ is an independent set; (2) every vertex in $S$ has at least one neighbor in $T;$ (3) every vertex in $T$ has at least two neighbors in $S.$ Then $P$ is not a longest $(x,y)$-path in $G.$ For every integer $n\ge 62$ we construct a counterexample of order $n.$ A revised version of this conjecture is posed.
\end{abstract}

\vskip 5mm
{\bf Keywords.} Longest cycle; longest path; chord in a cycle; $k$-connected graph

\vskip 3mm

{\bf 2020 Mathematics Subject Classification.} 05C38, 05C40, 05C35
\vskip 8mm

\section{Introduction}

We consider finite simple graphs and use standard terminology. The {\it order} of a graph is its number of vertices, and the
{\it size} is its number of edges. We denote by $|G|$, $e(G)$, $V(G)$ and $E(G)$ the order, size, vertex set and edge set of a graph $G$, respectively.
For $v\in V(G)$, let $N_G(v)$ denote the neighborhood of $v$ in $G$. When the graph is clear from the context, we omit the subscript $G$.
If $x,y$ are vertices in $G,$ an {\it $(x,y)$-path} is a path with endpoints $x$ and $y$.
For a vertex subset $S\subseteq V(G),$ we denote by $G[S]$ the subgraph of $G$ induced by $S.$

{\bf Definition.} Let $H$ be a subgraph of a graph $G.$ A vertex $v$ of $H$ is said to be {\it $H$-bound} if all the neighbors of $v$ in $G$ lie in $H;$ i.e., $N_G(v)\subseteq V(H).$

Thomassen's famous chord conjecture from 1976 \cite[Conjecture 8.1]{AG} and \cite[Conjecture 6]{T} states that
every longest cycle in a $3$-connected graph has a chord. This conjecture is still open. In 2024, the second author posed the following conjecture \cite[Conjecture 3]{Zhan}.

{\bf Conjecture 1.} {\it Let $G$ be a $k$-connected graph with $k\ge 2$ and let $x,\,y$ be two distinct vertices of $G.$ If $P$ is a longest $(x,y)$-path in $G,$
then $P$ contains $k-1$ internal $P$-bound vertices.}

Conjecture 1 has been proved for $2$-connected cubic graphs \cite{LL1} and for fork-free graphs \cite{LL2}.
Each of the cases $k=2,3$ of Conjecture 1 implies Thomassen's conjecture. The case $k=2$ of Conjecture 1 implies the following conjecture \cite[Conjecture 6]{Zhan}.

{\bf Conjecture 2.} (The ST conjecture) {\it Suppose that the vertex set of a graph $G$ consists of two disjoint sets $S$ and $T$ such that (1) $G[S]$ is an $(x,y)$-path $P$ and
$T$ is an independent set; (2) every vertex in $S$ has at least one neighbor in $T;$ (3) every vertex in $T$ has at least two neighbors in $S.$ Then $P$ is not a longest $(x,y)$-path in $G.$ }

In this paper for every integer $n\ge 62$ we construct a counterexample of order $n$ to Conjecture 2. Thus the case $k=2$ of Conjecture 1 is false.

In Section 2 we give the counterexamples, and in Section 3 we state revised versions of these two conjectures.

\section{Constructions and proofs}

We first construct a counterexample of order $62$.

Let $G$ have vertex set $S\cup T$, where
$$
 S=\{s_1,s_2,\ldots,s_{37}\},\qquad
 T=\{t_1,t_2,\ldots,t_{25}\},\qquad S\cap T=\varnothing.
$$
Let $x=s_1$ and $y=s_{37}$. Take exactly the edges $s_is_{i+1}$ with $1\le i\le36$ in $S$, so that
$$
 G[S]=P=s_1s_2\cdots s_{37}.
$$
The set $T$ is independent. The following neighborhoods determine all remaining edges.
\begingroup
\renewcommand{\arraystretch}{1.2}
\setlength{\arraycolsep}{8pt}
$$
\begin{array}{@{}lll@{}}
\toprule
\multicolumn{3}{c}{N(t_{1})=\{s_{2},s_{19},s_{36}\}}\\
\midrule
N(t_{2})=\{s_{4},s_{6}\} & N(t_{10})=\{s_{1},s_{3}\} & N(t_{18})=\{s_{12},s_{37}\}\\
N(t_{3})=\{s_{9},s_{11}\} & N(t_{11})=\{s_{1},s_{5}\} & N(t_{19})=\{s_{14},s_{37}\}\\
N(t_{4})=\{s_{13},s_{15}\} & N(t_{12})=\{s_{1},s_{7}\} & N(t_{20})=\{s_{16},s_{37}\}\\
N(t_{5})=\{s_{18},s_{20}\} & N(t_{13})=\{s_{1},s_{8}\} & N(t_{21})=\{s_{17},s_{37}\}\\
N(t_{6})=\{s_{22},s_{24}\} & N(t_{14})=\{s_{1},s_{21}\} & N(t_{22})=\{s_{30},s_{37}\}\\
N(t_{7})=\{s_{27},s_{29}\} & N(t_{15})=\{s_{1},s_{23}\} & N(t_{23})=\{s_{32},s_{37}\}\\
N(t_{8})=\{s_{31},s_{33}\} & N(t_{16})=\{s_{1},s_{25}\} & N(t_{24})=\{s_{34},s_{37}\}\\
N(t_{9})=\{s_{10},s_{28}\} & N(t_{17})=\{s_{1},s_{26}\} & N(t_{25})=\{s_{35},s_{37}\}\\
\bottomrule
\end{array}
$$
\endgroup

The graph $G$ is depicted in Figure 1.

\begin{figure}[!ht]
\centering
\includegraphics[width=.98\linewidth]{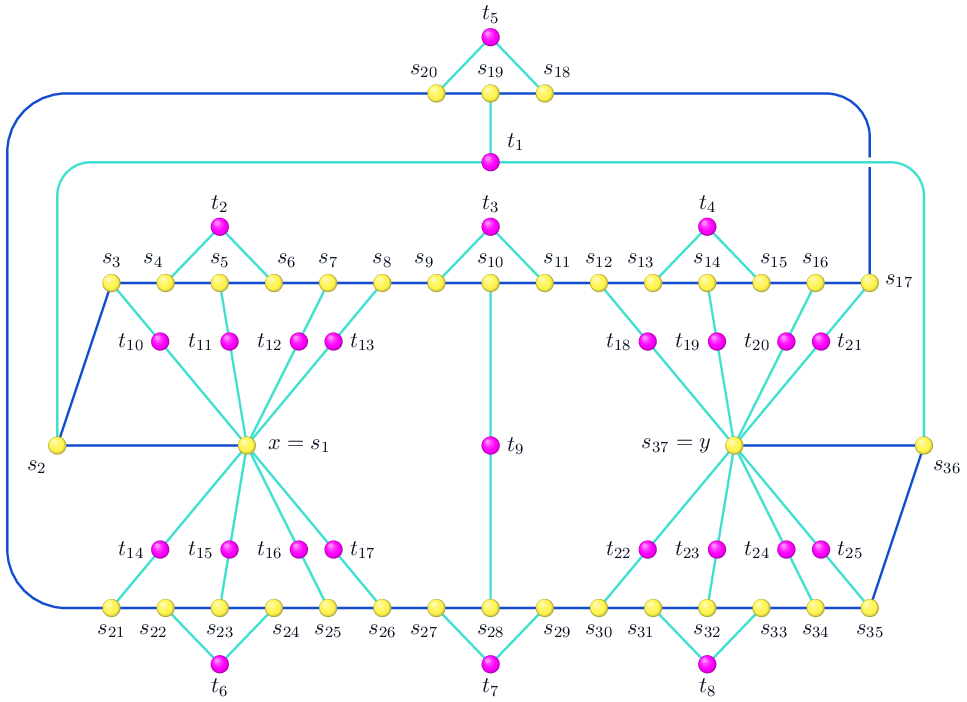}
\caption{The counterexample $G$. $S$ is shown in lemon yellow and $T$ in magenta.}
\label{fig:G}
\end{figure}

\begin{theorem}\label{thm:st}
The graph $G$  is a $2$-connected counterexample to Conjecture 2
of order $62$ and size $87$. Every internal vertex of $P$ has degree
three, as does $t_1$. Each of $t_2,\ldots,t_{25}$ has degree two.
\end{theorem}

{\bf Proof.}
By the table, each internal vertex of $P$ has one neighbor in $T$
and each endpoint has eight. $t_1$ has three neighbors in $S$ and every other vertex in $T$ has exactly two neighbors in $S$.
This verifies the degree assertions and
the hypotheses of the conjecture. We have $|G|=37+25=62$ and
$e(G)=36+3+24\cdot2=87$.

The paths $s_1t_{17}s_{26}$ and $s_{12}t_{18}s_{37}$ form two cycles
with the corresponding subpaths of $P$. They cover $S$ and share
$s_{12},\ldots,s_{26}$, so their union remains connected after any
vertex deletion. Each remaining vertex of $T$ still has a neighbor
in $S$. Hence $G$ is $2$-connected.

Partition $P$ into consecutive subpaths using the indicated ranges of subscripts.
\begingroup
\renewcommand{\arraystretch}{1.15}
\setlength{\arraycolsep}{3.4pt}
$$
\begin{array}{@{}c|ccccccccccc@{}}
i &0&1&2&3&4&5&6&7&8&9&10\\ \hline
P_i &1&2&3\text{--}8&9\text{--}11&12\text{--}17&18\text{--}20&
  21\text{--}26&27\text{--}29&30\text{--}35&36&37\\
|P_i| &1&1&6&3&6&3&6&3&6&1&1
\end{array}
$$
\endgroup
For $2\le i\le8$, let $D_i$ be $P_i$ with $t_i$ and its incident edges
added. Otherwise let $D_i=P_i$. A \emph{link} is a path of length two
with internal vertex $t_j$ for $10\le j\le25$.

We construct an auxiliary graph $H$ which is depicted in Figure 2.
To form $H$, start with the path $\seq{0,1,\ldots,10}$. Call its edges \emph{path edges}. Add the
four blue edges $\{0,2\}$, $\{0,6\}$, $\{4,10\}$ and $\{8,10\}$,
and the vertices $a,b$ with neighborhoods $\{1,5,9\}$ and $\{3,7\}$,
respectively. Each $(x,y)$-path $Q$ in $G$ determines a path $R$ in
this fixed graph $H$.

\begin{figure}[!ht]
\centering
\includegraphics[width=.85\linewidth]{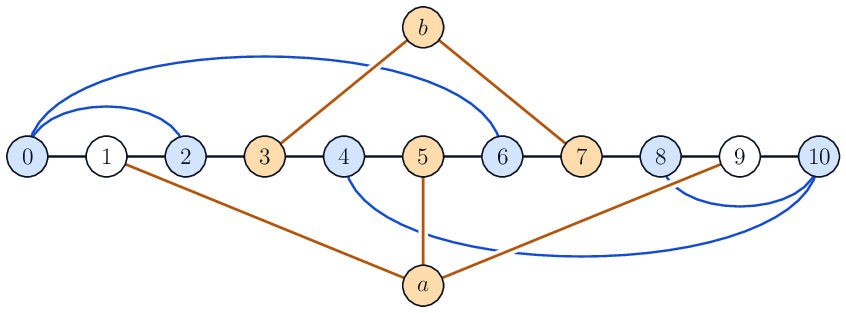}
\caption{The auxiliary graph $H$. The even integers are blue and the
vertices of $U=\{3,5,7,a,b\}$ are orange. Only labeled points are vertices.}
\label{fig:aux}
\end{figure}

Fix an $(x,y)$-path $Q$ in $G$. For $1\le i\le9$, two edges
of $P$ leave $D_i$. If $i$ is odd, only one other edge leaves
$D_i$, going to $t_1$ or $t_9$. If $i$ is even, the four links at
$D_i$ all lead to the same endpoint of $Q$, namely $x$ for $i=2,6$
and $y$ for $i=4,8$. Their internal vertices have degree two, so $Q$
can use at most one of these links. Thus $Q$ uses at most three edges
leaving $D_i$. A visit to $D_i$ is a maximal nonempty subpath of $Q$ lying in $D_i$,
possibly a single vertex. Since neither endpoint of $Q$ lies in $D_i$
for $1\le i\le9$, each visit uses two distinct edges leaving $D_i$. Hence $Q$ visits $D_i$ at most once.

Let $L=\{t_{10},\ldots,t_{25}\}$ be the set of internal vertices of
the links. The sets $V(D_0),\ldots,V(D_{10}),\{t_1\},\{t_9\}$ partition
$V(G)\setminus L$. Define the vertex map
$\varphi\colon V(G)\setminus L\to V(H)$ by
$$
 \varphi(v)=
 \begin{cases}
 i & \text{if }v\in V(D_i),\quad 0\le i\le10,\\
 a & \text{if }v=t_1,\\
 b & \text{if }v=t_9.
 \end{cases}
$$
Thus $a$ and $b$ are the images of $t_1$ and $t_9$, respectively.
Also, $\varphi(t_2)=2$ since $t_2\in V(D_2)$.

Read $Q$ from $x$ to $y$, omitting the vertices in $L$. Replace each
remaining vertex $v$ by $\varphi(v)$. Keep only the first term of
each maximal sequence of consecutive equal terms. The resulting
sequence defines a path $R$ starting at $0$ and ending at $10$. It has no repeated vertex
because $Q$ visits each $D_i$ at most once. The following three rules
specify its edges.

\smallskip
\noindent{\bf 1. Path edges.}
For $0\le i\le9$, the edge $\{i,i+1\}$ belongs to $R$ if and only
if $Q$ uses the edge of $P$ joining $P_i$ to $P_{i+1}$ in either
direction. Edges within $D_i$ disappear.

\smallskip
\noindent{\bf 2. Links.}
A blue edge belongs to $R$ if and only if $Q$ uses a link whose
internal vertex is one of the four vertices listed below that edge.
$$
\begin{array}{@{}c@{\quad}c@{\quad}c@{\quad}c@{}}
\toprule
\{0,2\} & \{0,6\} & \{4,10\} & \{8,10\}\\
\midrule
\{t_{10},t_{11},t_{12},t_{13}\} & \{t_{14},t_{15},t_{16},t_{17}\} &
\{t_{18},t_{19},t_{20},t_{21}\} & \{t_{22},t_{23},t_{24},t_{25}\}\\
\bottomrule
\end{array}
$$

\noindent{\bf 3. Edges incident with $a$ or $b$.}
An edge in the first row belongs to $R$ if and only if the edge
below it belongs to $Q$.
$$
\begin{array}{@{}c@{\qquad}ccccc@{}}
\toprule
\text{Edge of }H & 1a & 5a & 9a & 3b & 7b\\
\midrule
\text{Edge of }G & s_2t_1 & s_{19}t_1 & s_{36}t_1 & s_{10}t_9 & s_{28}t_9\\
\bottomrule
\end{array}
$$
These rules show that $R$ is a simple $(0,10)$-path in $H$.

\medskip
\noindent{\bf Example.}
Consider the $(x,y)$-path
$$
 Q=s_1t_{10}s_3s_2t_1s_{36}s_{37}.
$$
The link $s_1t_{10}s_3$ gives the blue edge $\{0,2\}$. The visit to
$D_2$ consists of $s_3$ alone. The next edge $s_3s_2$ takes us from
$D_2$ to $D_1$, giving $\{1,2\}$. The two edges $s_2t_1$ and
$t_1s_{36}$ give $1a$ and $9a$, respectively, since $t_1$ is retained
as $a$. Finally, $s_{36}s_{37}$ gives $\{9,10\}$. Thus
$$
\begin{aligned}
 R&=\seq{0,2,1,a,9,10},\\
 E(R)&=\big\{\{0,2\},\{1,2\},1a,9a,\{9,10\}\big\}.
\end{aligned}
$$
For instance, $0$ and $1$ both occur on $R$, but $\{0,1\}\notin E(R)$
because $s_1s_2\notin E(Q)$. Thus the vertices visited by $R$ need
not induce a path in $H$.

Return to an arbitrary $Q$ and its corresponding path $R$. Let $r$ count the vertices of $R$ in $\{2,4,6,8\}$ and let
$U=\{3,5,7,a,b\}$. We claim that
$$
 |Q|\le 2+6r+(r+1)+2|V(R)\cap U|+|E(R)\cap\{3b,5a,7b\}|.
 \eqno (1)
$$
The first two terms count $x,y$ and allow six vertices for each
visited $D_i$ with $i\in\{2,4,6,8\}$. Indeed, a spanning path of
such a $D_i$ would have to join its two leaves. The third vertex
of $P_i$ and $t_i$ would then both be internal, forcing the entire
$4$-cycle through them into the path.

The $r+2$ even integers along $R$ divide it into $r+1$ intervals.
Each interval is a blue edge or has interior of the form
$\seq{j}$ or $\seq{j,c,k}$, where $j,k$ are odd and $c\in\{a,b\}$.
Indeed, each odd integer has only one neighbor outside the numbered
path. Temporarily count each visited $D_i$ with odd $i$ as one vertex.
Excluding its endpoints, each interval then contributes one vertex
of $Q$ (the internal vertex of a link or the vertex counted for $D_j$),
plus two if it contains $c$ (one for the vertex of $Q$ mapped to $c$ and one for $D_k$).

Now let $i\in\{3,5,7\}$ occur on $R$. The endpoints of $P_i$ are
opposite vertices of the $4$-cycle $D_i$. If $R$ uses both path edges
at $i$, the visit uses three vertices, two more than counted. Otherwise
the visit uses at most four vertices and thus contributes at most three
additional vertices. The term $2|V(R)\cap U|$ allows two additional
vertices in either case. In the latter case, the unique edge of $R$
at $i$ in $\{3b,5a,7b\}$ allows one more. Since $D_1,D_9$ are singletons,
this proves (1).

If $r\le3$, then (1) gives $|Q|\le 2+3\cdot6+4+2\cdot5+3=37$.

Suppose $r=4$. Each of $2,4,6,8$ retains both path edges on $R$ unless it uses
its blue edge. Thus at most one of $2,6$ and at most one of $4,8$
can lose a path edge, since $0$ and $10$ have degree one on $R$.

If $b$ occurs, then $R$ contains $\seq{3,b,7}$ in some direction.
Exactly one path edge is missing at each of $3,7$. The even
endpoints of the two missing edges must therefore be $2,8$ or $4,6$.
In the first case
$4,6$ retain both path edges, giving the cycle $\seq{3,4,5,6,7,b,3}$.
In the second case the blue edges at $4,6$ and their remaining path
edges force $R=\seq{0,6,5,4,10}$, which omits $2$ and $8$.
Thus $b$ is absent.

If $R$ uses $5a$, exactly one path edge at $5$ is missing. By the
symmetry $i\mapsto10-i$ of $H$, we may assume it is $\{5,6\}$.
Then $R$ uses $\{0,6\}$, so $2$ retains both path edges. Since
$\{0,1\}$ and $b$ are absent, $R$ must use $1a$ at $1$ and
$\{3,4\}$ at $3$. Together with $\{4,5\}$ and $5a$ these edges
give the cycle $\seq{1,2,3,4,5,a,1}$, a contradiction.

Hence $a$, if present, joins $1$ and $9$. In that case $R$ must
start and finish with blue edges. Indeed, if $\{0,1\}$ were used,
$2$ would retain $\{1,2\}$, giving $1$ degree three on $R$.
The argument at $9$ is symmetric. Of the five intervals, two are
then blue edges and one contains $\seq{1,a,9}$ in some direction.
The two remaining intervals can contain only one odd integer each,
so at most two of $3,5,7$ occur.

Whether or not $a$ occurs, $R$ therefore contains at most three
vertices of $U$ and uses none of $3b,5a,7b$. By (1),
$$
 |Q|\le 2+4\cdot6+5+2\cdot3=37=|P|.
$$
Hence $P$ is a longest $(x,y)$-path in $G$.\qedm

{\bf Remark.} An exhaustive computation shows that there are exactly \(16554\) distinct \((x,y)\)-paths in \(G\), and all have order at most $37$.
Among these paths, there are $1072$ longest \((x,y)\)-paths.

Next we construct counterexamples of every order at least $62$.

{\bf Corollary 2.}
{\it For every integer $n\ge62$, there is a $2$-connected counterexample
$G_n$ to Conjecture 2 of order $n$ and size $2n-37$. The same
induced path $P=s_1s_2\cdots s_{37}$ is a longest $(x,y)$-path in
every $G_n$. Each internal vertex of $P$ has degree three. Among the
vertices outside $P$, exactly one has degree three and all others
have degree two.}

\pf
Let $G_{62}=G$. Theorem~\ref{thm:st} gives the result for $n=62$.
For $n\ge63$, obtain $G_n$ from $G$ by adding $n-62$ independent
vertices $t_{26},\ldots,t_{n-37}$ with
$$
 N_{G_n}(t_j)=\{x,y\}=\{s_1,s_{37}\}
 \qquad (26\le j\le n-37).
$$
Let $T_n=\{t_1,\ldots,t_{n-37}\}$. Then $G_n[S]=P$ and $T_n$ is
independent. Each vertex of $S$ retains a neighbor in $T$, and each
vertex of $T_n$ has at least two neighbors in $S$. Thus $S,T_n$
satisfy the hypotheses of the ST conjecture.

Let $v\in V(G_n)$. Since $G$ is $2$-connected, the subgraph of $G_n-v$
induced by $V(G)\setminus\{v\}$ is connected. At least one of $x$ and $y$
remains. Each remaining new vertex is adjacent to every remaining endpoint.
Hence $G_n-v$ is connected, so $G_n$ is $2$-connected.

Let $Q$ be an $(x,y)$-path in $G_n$. If $Q$ contains a new vertex
$t_j$, then both $xt_j$ and $t_jy$ belong to $Q$, since $t_j$ is
internal on $Q$ and has degree two. Since $x$ and $y$ are the endpoints
of $Q$, it follows that $Q=xt_jy$, a path of length two. If $Q$ contains
no new vertex, it lies in $G$, so $|Q|\le37$
by Theorem~\ref{thm:st}. In either case $|Q|\le |P|$, proving that
$P$ remains a longest $(x,y)$-path.

Each new vertex contributes two edges, so
$$
 |G_n|=62+(n-62)=n,\qquad e(G_n)=87+2(n-62)=2n-37.
$$
Only the two endpoints of $P$ gain neighbors. Their degrees are now
$9+(n-62)=n-53$. Every internal vertex of $P$ retains degree three,
and each new vertex has degree two. Hence $t_1$ is still the only
vertex of degree three in $T_n$.\qedm

\section{Revised conjectures}

Recently the second author has revised the two conjectures as follows.

{\bf Conjecture 3.} (X. Zhan, 2026) {\it Let $G$ be a $k$-connected graph with $k\ge 3$ and let $x,\,y$ be two distinct vertices of $G.$ If $P$ is a longest $(x,y)$-path in $G,$
then $P$ contains $k-1$ $P$-bound vertices.}

{\bf Conjecture 4.} (X. Zhan, 2026) {\it Suppose that the vertex set of a graph $G$ consists of two disjoint sets $S$ and $T$ such that (1) $G[S]$ is an $(x,y)$-path $P$ and
$T$ is an independent set; (2) every vertex in $S$ has at least one neighbor in $T;$ (3) every vertex in $T$ has at least three neighbors in $S.$ Then $P$ is not a longest $(x,y)$-path in $G.$ }

{\bf Theorem 3.} {\it Conjecture 4 is equivalent to
the following assertion: In every $3$-connected graph, for every edge $f$,
each cycle of maximum length among the cycles containing $f$ has a chord.}

{\bf Proof.}
Assume that Conjecture~4 holds. Let $D$ be a longest cycle through
an edge $f=xy$ of a $3$-connected graph $H$. Suppose that $D$ is chordless. Each vertex of $D$ has a neighbor outside $D$,
since its degree is at least three. Every component of $H-V(D)$ has at
least three distinct neighbors on $D$, since deleting at most two
vertices cannot disconnect $H$.

Delete $f$, contract each component of $H-V(D)$ to a single vertex and
discard loops and repeated edges. Let $S=V(D)$ and let $T$ be the set
of contracted vertices. Let $G'$ be the resulting graph and $P=D-f$.
Since $D$ is chordless, $G'[S]=P$. The set $T$ is independent because
distinct components of $H-V(D)$ have no edges between them.
The neighbor conditions proved above allow us to apply Conjecture~4,
giving an $(x,y)$-path $W$ in $G'$ longer than $P$. For each segment
$utv$ of $W$ with $t\in T$, choose neighbors of $u$ and $v$ in the
component represented by $t$ and join them within that component.
If the chosen neighbors coincide, use the one-vertex path. Replacing
each $t$ by the corresponding path gives a simple path in $H-f$ with
at least $|W|$ vertices, since the components are disjoint and avoid $S$.
Adding $f$ gives a cycle through $f$ longer than $D$, a contradiction.

Conversely, suppose that Conjecture~4 fails. Choose a counterexample
$G$ of minimum order, with partition $S,T$ and induced $(x,y)$-path $P$.
Since $T\ne\varnothing$ and each of its vertices has at least three
neighbors in $S$, we have $|S|\ge3$. Thus $xy\notin E(G)$. Let $f=xy$
and $H=G+f$. The cycle $C=P+f$ is chordless. Deleting $f$ from any
longer cycle through $f$ would give an $(x,y)$-path in $G$ longer than $P$.
We show that $H$ is $3$-connected. Deleting at most two
vertices leaves each remaining vertex of $T$ adjacent to a remaining
vertex of $C$. Suppose that $H$ has a separating set of
size at most two. It must consist of two nonconsecutive vertices $a,b$ of $C$. Let $Q$ be the
$(a,b)$-subpath of $P$. Both $Q$ and the other $(a,b)$-subpath of $C$
have internal vertices. Their interiors belong to distinct components
of $H-\{a,b\}$.

Let $T_0$ consist of the vertices of $T$ adjacent to an internal vertex
of $Q$. Every neighbor of a member of $T_0$ lies on $Q$, since otherwise
the two interiors would be joined in $H-\{a,b\}$. Delete from $Q$ each
of $a,b$ that has no neighbor in $T_0$, and denote the remaining path
by $Q_0$. Every vertex of $Q_0$ has a neighbor in $T_0$, and each member
of $T_0$ still has at least three neighbors on $Q_0$. In particular $Q_0$
has at least three vertices since $T_0$ is nonempty. The graph
$G[V(Q_0)\cup T_0]$ omits every internal vertex of the other $(a,b)$-subpath
of $C$, so it has smaller order. By minimality, it contains a path
between the endpoints of $Q_0$ longer than $Q_0$. This path avoids
$V(P)\setminus V(Q_0)$ because $T_0\cap V(P)=\varnothing$. Replacing
$Q_0$ in $P$ therefore produces a longer simple $(x,y)$-path in $G$,
a contradiction. Hence $H$ is $3$-connected, and $C$ contradicts the
asserted property of cycles through $f$.\hfill\qedm

\section*{\normalsize Declaration of AI Use}

ChatGPT was used to assist in developing and checking the proofs. The authors independently verified all mathematical arguments,
wrote the paper, and take full responsibility for its content.

\end{document}